\documentclass[12pt]{amsart}
\usepackage[margin=1in]{geometry}
\usepackage{amssymb}
\usepackage{tikz}
\usetikzlibrary{patterns}

\usepackage{algpseudocode}

\makeatletter
\@namedef{subjclassname@2020}{\textup{2020} Mathematics  Subject  Classification}
\makeatother

\usepackage{todonotes}

\usepackage {hyperref}
\usepackage{comment}
\hypersetup {
    colorlinks = true,
    linktoc = all,
    linkcolor = blue,
    citecolor = red
}

\newtheorem{theorem}{Theorem}[section]
\newtheorem{lemma}[theorem]{Lemma}
\newtheorem{proposition}[theorem]{Proposition}
\newtheorem{corollary}[theorem]{Corollary}

\newtheorem{conjecture}[theorem]{Conjecture}
\newtheorem{question}[theorem]{Question}

\theoremstyle{definition}

\newtheorem{example}[theorem]{Example}

\theoremstyle{remark}
\newtheorem{remark}[theorem]{Remark}

\numberwithin{equation}{section}

\newcommand{\josh}[1]{{\color{orange}{Josh:\ #1}}}

\DeclareMathOperator{\rk}{rk}
\DeclareMathOperator{\id}{id}

\newcommand{\RR}{\mathbb{R}}
\newcommand{\ZZ}{\mathbb{Z}}
\newcommand{\QQ}{\mathbb{Q}}

\newcommand{\PP}{\mathbb{P}}
\newcommand{\kk}{\mathbf{k}}

\newcommand{\frS}{\mathfrak{S}}
\newcommand{\calO}{\mathcal{O}}

\begin{document}

\title{The Boolean algebra and its quotient by the long element}


\author{Joshua Hallam}
\address{Department of Mathematics, Loyola Marymount University, Los Angeles, CA 90045 USA}
\email{joshua.hallam@lmu.edu}

\author{John Machacek}
\address{Department of Mathematics and Computer Science, Hampden-Sydney College, Hampden Sydney, VA 23943 USA}
\email{jmachacek@hsc.edu}




\begin{abstract}
We study the combinatorics and topology of the quotient poset arising from the action of the long element of the symmetric group on the Boolean algebra. Our main results include formulas for the Whitney numbers of the first and second kinds, the M\"obius function, and the characteristic polynomial. We also investigate the topology of its order complex, formulate a conjecture on its homology groups, and compare it with the geometric quotient of the type $A$ Coxeter complex.
\end{abstract}

\maketitle

\section{Introduction}

We set $[n] := \{1,2,\dots, n\}$ and let $2^{[n]}$ denote the powerset of $[n]$.
The \emph{Boolean algebra} is the poset $B_n := (2^{[n]}, \subseteq)$ consisting of subsets of $[n]$ ordered by inclusion.
Further, we let $\binom{[n]}{k}$ denote the collection of $k$-element subsets of $[n]$.
The Boolean algebra is ranked by cardinality so that for $X \in B_n$ we have $\rk X = |X|$.
Thus, we have that $\binom{[n]}{k}$ consists of exactly the elements of $B_n$ of rank equal to $k$.

The \emph{symmetric group} $\frS_n$ is the group of all permutations of $[n]$.
So, any subgroup $G \leq \frS_n$ acts on $B_n$ via 
\[\pi \cdot \{i_1, \dots, i_{\ell}\} = \{\pi(i_1), \dots, \pi(i_{\ell})\}\]
for each $\pi \in G$.
This action respects rank in that if $X \in \binom{[n]}{k}$ and $\pi \in G$ it follows that $\pi \cdot X \in \binom{[n]}{k}$.
We obtain a \emph{quotient poset} $B_n / G$ where elements are the orbits of the action, with an orbit $\calO$ being less than an orbit $\calO'$ if and only if $X \subseteq X'$ for some $X \in \calO$ and $X' \in \calO'$.

The \emph{long element} $w_0$ of $\frS_n$ is $[n,n-1,\dots,2,1]$ in one line notation.
This is the unique element of maximum length when $\frS_n$ is considered as a Coxeter group with generators being the transpositions $(i,i+1)$ for $1 \leq i \leq n-1$.
In cycle notation $w_0$ is the product of the transpositions $(i,n-i+1)$ for $1 \leq i \leq \lfloor \frac{n}{2} \rfloor$.
So, $w_0^2$ is the identity permutation.
The permutation is fixed-point free when $n$ is even and has $\lceil \frac{n}{2} \rceil$ as its unique fixed point when $n$ is odd.

\begin{figure}
\centering
\begin{tikzpicture}
\node (t) at (0,6) {$\{1,2,3\}$};
\node (x) at (-2,4) {$\{1,2\} \sim \{2,3\}$};
\node (y) at (2,4) {$\{1,3\}$};
\node (r) at (-2,2) {$\{1\} \sim \{3\}$};
\node (s) at (2,2) {$\{2\}$};
\node (b) at (0,0) {$\varnothing$};

\node  at (1,0) {$\textcolor{red}{+1}$};
\node at (-3.5,2) {$\textcolor{red}{-1}$};
\node at (3,2) {$\textcolor{red}{-1}$};
\node at (-4,4) {$\textcolor{red}{+1}$};
\node at (3,4) {$\textcolor{red}{0}$};
\node  at (1.25,6) {$\textcolor{red}{0}$};
\draw (b) -- (r);
\draw (b) -- (s);
\draw (r) -- (x);
\draw (r) -- (y);
\draw (s) -- (x);
\draw (x) -- (t);
\draw (y) -- (t);
\end{tikzpicture}
\label{fig:P3}
\caption{The Hasse diagram of the poset $P_3$ together with the M\"obius values in \textcolor{red}{red}.}
\end{figure}
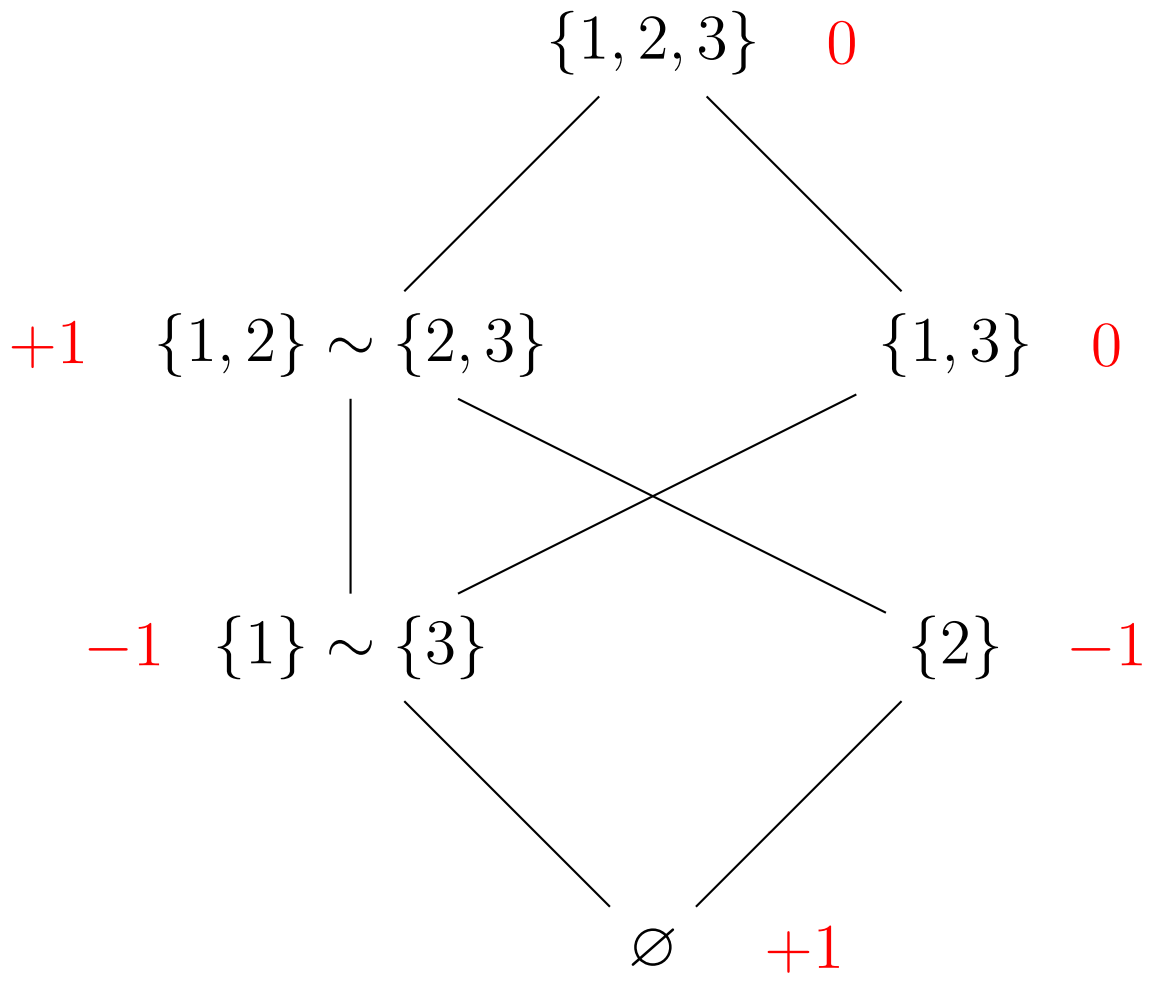

We set $P_n = B_n / w_0$, where we have identified $w_0$ with the subgroup it generates.
Since the long element is an involution, the subgroup generated by $w_0$ is $\{\id, w_0\}$.
The Hasse diagram of the poset $P_3$ is shown in Figure~\ref{fig:P3}.
From previous work, we immediately find that $P_n$ has many nice combinatorial properties.
Firstly, we inherit a rank function from the Boolean algebra where $\mathcal{O} \in P_n$ has $\rk \mathcal{O}  = \rk A = |A|$ for any $A \in \mathcal{O}$.
Work of Stanley~\cite{Peck} implies that $P_n$ will be rank symmetric, rank unimodal, and strongly Sperner since it is the quotient of the Boolean algebra by a subgroup of the symmetric group.
By work of Duffus, McKibben-Sanders, and Thayer~\cite[Theorem 5]{duffus2012} our poset $P_n$ in fact has the stronger property of admitting a symmetric chain decomposition.

We will not only further study the combinatorics of $P_n$, but as is common with posets, we will also consider topological aspects.
The \emph{order complex} $\Delta(P)$ of a poset $P$ is the simplicial complex whose faces are chains of $P$.
We let $\overline{P}$ denote a poset $P$ with its maximum element and its minimum element removed if they exist.
So, $\overline{B}_n$ denotes the Boolean algebra with maximum element $[n]$ and minimum element $\varnothing$ removed.
The face poset of the boundary of an $(n-1)$-simplex is $\overline{B}_n$, and the order complex $\Delta(\overline{B}_n)$ gives the Coxeter complex of type $A_{n-1}$.
Observe that we have
\[\overline{P}_n = \overline{(B_n / w_0)} = \overline{B}_n / w_0\]
and this will be the poset whose topology we are interested in.

\begin{remark}
One motivation for this work is an analogy with previous work that can be considered a type $C_n$\footnote{This is also type $B_n$, but we will use only $C_n$ to avoid confusion with the Boolean algebra.} version.
One can consider the poset $Q_n$ of all nonzero sign vectors $\{-,0,+\}^n \setminus \{0^n\}$ ordered by $v < v'$ if and only if $v_i = v'_i$ whenever $v_i \neq 0$.
The long element in type $C_n$ is the map $-\id$ on $\RR^n$.
We have a natural action of $-\id$ on $Q_n$, and $Q_n / -\id$ is a poset on projective sign vectors where an example orbit is $\{(+,0,-,-), (-,0,+,+)\}$.
In this case one finds that $\Delta(Q_n / -\id)$ is homeomorphic to $\RR\PP^{n-1}$.
The complex $\Delta(Q_n / -\id)$ has nice Coxeter-style combinatorics~\cite{BDM}.
Also, the poset $Q_n$ and certain subposets play a role in total positivity and some related physics~\cite{KW,Mach,KM}.
\end{remark}

\begin{remark}
Another motivation is that the complex $\Delta(\overline{B}_n / w_0)$ can be thought of as some type of quotient of the type $A_{n-1}$ Coxeter complex.
However, this is a different quotient from that treated by Reiner~\cite{Reiner}.
This difference arises because one can either take the order complex of a quotient poset (as we do) or take a quotient of an order complex (as was done by Reiner).
In our case, the operations of taking the quotient and taking the order complex do not commute~(see, e.g.,~\cite{BabsonKozlov}).
\end{remark}

\section{Enumeration}

\subsection{Losanitsch's triangle and Whitney Numbers of the Second Kind}
\label{sec:Whitney2}
The \emph{Whitney numbers of the second kind} are
\[W_k(P_n) = | \{ \mathcal{O} \in P_n : \rk \mathcal{O} = k\}|\]
for $0 \leq k \leq n$.
We now wish to compute these numbers.
To do so, we must analyze the orbits of the action of $w_0$ all of which will have size $1$ or $2$.

The sets $\{i,n-i+1\} \in \binom{[n]}{2}$ for $1 \leq i \leq \lfloor \frac{n}{2} \rfloor$ are always fixed points for the action of $w_0$.
In the case $n$ is odd we have the additional singleton $\{\frac{n+1}{2}\} \in \binom{[n]}{1}$ as a fixed point.
For $A \in \binom{[n]}{k}$ for some $1 \leq k \leq n$ with $w_0 \cdot A = A$, then $i \in A$ if and only if $n-i+1 \in A$ for any $1 \leq i \leq \lfloor \frac{n}{2} \rfloor$.
From this observation, the following are immediate.

\begin{lemma}
If $A \in \binom{[n]}{k}$ with $n$ even and $k$ even, then $w_0 \cdot A = A$ if and only if $A = A' \cup A''$ for $A' \in \binom{[n/2]}{k/2}$ and $A'' = \{n-i+1 : i \in A'\}$.
\label{lem:ee}
\end{lemma}

\begin{lemma}
If $A \in \binom{[n]}{k}$ with $n$ even and $k$ odd, then $w_0 \cdot A \neq A$.
\label{lem:eo}
\end{lemma}

\begin{lemma}
If $A \in \binom{[n]}{k}$ with $n$ odd and $k$ even, then $w_0 \cdot A = A$ if and only if $A = A' \cup A''$ for $A' \in \binom{[(n-1)/2]}{k/2}$ and $A'' = \{n-i+1 : i \in A'\}$.
\label{lem:oo}
\end{lemma}

\begin{lemma}
If $A \in \binom{[n]}{k}$ with $n$ odd and $k$ odd, then $w_0 \cdot A = A$ if and only if $A = A' \cup \{(n+1)/2\} \cup A''$ for $A' \in \binom{[(n-1)/2]}{(k-1)/2}$ and $A'' = \{n-i+1 : i \in A'\}$.
\label{lem:oo}
\end{lemma}

\begin{theorem}
For any $0 \leq k \leq n$
\[W_k(P_n) = 
    \begin{cases}
        \frac{1}{2}\left( \binom{n}{k} + \binom{n/2}{k/2} \right) & \text{if } n \text{ is even and } k \text{ is even;}\\
        \frac{1}{2}\binom{n}{k} & \text{if } n \text{ is even and } k \text{ is odd;}\\
        \frac{1}{2}\left( \binom{n}{k} + \binom{(n-1)/2}{k/2} \right) & \text{if } n \text{ is odd and } k \text{ is even;}\\
        \frac{1}{2}\left( \binom{n}{k} + \binom{(n-1)/2}{(k-1)/2} \right) & \text{if } n \text{ is odd and } k \text{ is odd.}\\
    \end{cases}
\]
give the Whitney numbers of the second kind for $P_n$.
\label{thm:Whitney2}
\end{theorem}
\begin{proof}
The theorem follows from Lemma~\ref{lem:ee}~-~Lemma~\ref{lem:oo} along with noting that every orbit has size $1$ or $2$.
The Whitney numbers of the second kind count the number of orbits, and the number of orbits on $\binom{[n]}{k}$ is half of the quantity $\binom{n}{k}$ plus the number of fixed points.
\end{proof}

From Theorem~\ref{thm:Whitney2} we can see that just as the Whitney numbers $W_k(B_n) = \binom{n}{k}$ give \emph{Pascal's triangle}, the Whitney numbers $W_k(P_n)$ give \emph{Losanitsch's triangle}~\cite{Los} which can be found in the Online Encyclopedia of Integer Sequences as~\cite[A034851]{oeis}.

\begin{corollary}
For any $n\geq 1$,
    \[|P_n| = \sum_{k=0}^n W_k(P_n) = 2^{n-1} + 2^{\lceil n/2 \rceil - 1}\]
    gives the cardinality of $P_n$.
    \label{cor:PnCardinality}
\end{corollary}
\begin{proof}
    We use Theorem~\ref{thm:Whitney2}.
    When $n$ is even
    \[\sum_{k=0}^n W_k(P_n) = \frac{1}{2} \sum_{k = 0}^n \binom{n}{k} + \frac{1}{2}\sum_{j=0}^{n/2} \binom{n/2}{j} = 2^{n-1} + 2^{n/2-1} \]
    and the result is true.
    When $n$ is odd
    \[\sum_{k=0}^n W_k(P_n) = \frac{1}{2} \sum_{k = 0}^n \binom{n}{k} + \sum_{j=0}^{(n-1)/2} \binom{(n-1)/2}{j} = 2^{n-1} + 2^{(n-1)/2} \]
    and the proof of the corollary is complete.
\end{proof}

By Corollary~\ref{cor:PnCardinality} we get the cardinalities of the posets $P_n$ for any $n \geq 1$ and find that they are also in the Online Encyclopedia of Integer Sequences~\cite[A005418]{oeis}

\subsection{M\"{o}bius values and Whitney Numbers of the First Kind}
\label{sec:Whitney1}
Given a poset $P$ with a minimum element $\hat{0}$, the \emph{(one-variable) M\"obius function} is the recursively defined function given by
$$
\mu(x) =\begin{cases}
    1 & \text{if } x =\hat{0}\\
    -\displaystyle\sum_{y<x} \mu(y) & \text{otherwise}
\end{cases}
$$
While there is a notion of a two-variable M\"obius function, we will mainly  be interested in the one-variable version and henceforth only refer to the one-variable M\"obius function as the M\"obius function. The  M\"obius function values of $P_3$ are shown in \textcolor{red}{red} in Figure~\ref{fig:P3}.

\emph{Whitney numbers of the second kind} are
\[w_k(P_n) = \sum_{\substack{\mathcal{O} \in P_n \\ \rk \mathcal{O} = k}} \mu(\mathcal{O})\]
for $0 \leq k \leq n$ where $\mu(\mathcal{O})$ denotes the M\"{o}bius function on $P_n$.
From Figure~\ref{fig:P3}, we see that 
$$
w_0(P_3)=1 \qquad w_1(P_3)=-2 \qquad w_2(P_3)=1  \qquad w_3(P_3)=0
$$
We now wish to compute these numbers for $P_n$ in general.
First, we must understand $\mu(\mathcal{O})$ for any $\mathcal{O} \in P_n$.

\begin{lemma}
    Consider $\mathcal{O} = \{A,B\} \in P_n$ such that there exists $x \in A \setminus B$.
    Then the closed interval $[\{\{x\}, \{w_0(x)\}\}, \mathcal{O}]$ is isomorphic to the Boolean algebra $B_{\rk{\mathcal{O}} - 1}$. 
    \label{lem:BooleanInterval}
\end{lemma}
\begin{proof}
Since $\mathcal{O} = \{A,B\}$ and $x \in A \setminus B$ it follows that the closed interval $[\{\{x\}, \{w_0(x)\}\}, \mathcal{O}]$ consists of orbits $\{A', B'\}$ such that $x \in A' \subseteq A$ and $B' = w_0(A')$.
Thus the closed $[\{\{x\}, \{w_0(x)\}\}, \mathcal{O}]$ is isomorphic to the Boolean algebra consisting of all subsets of $A$ that contain $x$.
This Boolean algebra has rank $|A| - 1 = \rk \mathcal{O} - 1$. \end{proof}

\begin{lemma}
    If $\mathcal{O} = \{A\} \in P_n$ is the orbit of a fixed point, then the closed interval $[\{\emptyset\}, \mathcal{O}]$ is isomorphic to $P_{\rk \mathcal{O}}$.
    \label{lem:FixedPtInterval}
\end{lemma}
\begin{proof}
    If $A = \{a_1 < a_2 < \cdots < a_m\} \subseteq [n]$, then we get an isomorphism from $[\{\emptyset\}, \mathcal{O}]$ to $P_{\rk \mathcal{O}}$ induced by the standardization map $a_i \mapsto i$ for $1 \leq i \leq m$.
\end{proof}

\begin{lemma}
    If $\mathcal{O} \in P_n$ is not the orbit of a fixed-point, then $\mu(\mathcal{O}) = (-1)^{\rk \mathcal{O}}$.
    \label{lem:notfixedpt}
\end{lemma}
\begin{proof}
    We will proceed by induction on $\rk \mathcal{O}$, the base case is immediate.
    Since $\mathcal{O}$ is not the orbit of a fixed point, we have $\mathcal{O} = \{A,B\}$ with $A \neq B$.
    It follows that there exists $x \in A \setminus B$.
    We can decompose the closed interval $[\emptyset, \mathcal{O}]$ as
    \[ [\{\emptyset\}, \mathcal{O}] = [\{\emptyset\}, \mathcal{O}'] \uplus [\mathcal{O}'', \mathcal{O}] \]
    where $\mathcal{O'} = \{A \setminus \{x\}, B \setminus \{w_0(x)\}\}$ and $\mathcal{O}'' = \{\{x\}, \{w_0(x)\}\}$.
    The closed interval $[\mathcal{O}'', \mathcal{O}]$ is isomorphic to a Boolean lattice of rank equal to $\rk \mathcal{O} -1$ by Lemma~\ref{lem:BooleanInterval}.
    Also, $[\mathcal{O}'', \mathcal{O}]$ does not contain any orbit of a fixed point because $x$ will be contained in exactly one of the two sets of any orbit in this interval.
    Thus, we know the value of the M\"{o}bius function for each element of $[\mathcal{O}'', \mathcal{O}]$ by induction.
    We now compute
    \begin{align*}
        \mu(\mathcal{O}) &= - \sum_{\mathcal{T} < \mathcal{O}} \mu(\mathcal{T}) \\
        &=- \sum_{\emptyset \leq \mathcal{T} \leq \mathcal{O}'} \mu(\mathcal{T}) - \sum_{\mathcal{O}'' \leq \mathcal{T} < \mathcal{O}} \mu(\mathcal{T}) \\
         &=- \sum_{\mathcal{O}'' \leq \mathcal{T} < \mathcal{O}} \mu(\mathcal{T})\\
         &=- \sum_{\mathcal{O}'' \leq \mathcal{T} < \mathcal{O}} (-1)^{\rk \mathcal{T}}\\
         &= - \sum_{r=1}^{\rk \mathcal{O}-1} (-1)^r \binom{\rk \mathcal{O} - 1}{r-1}\\
        &= \sum_{r=1}^{\rk \mathcal{O}-1} (-1)^{r-1} \binom{\rk \mathcal{O} - 1}{r-1}\\
        &= \sum_{r=0}^{\rk \mathcal{O}-2} (-1)^{r} \binom{\rk \mathcal{O} - 1}{r}\\
        &= (-1)^{\rk \mathcal{O}} 
    \end{align*}
    and find that our result holds.
\end{proof}

\begin{lemma}
    If $\mathcal{O} = \{A\} \in P_{2m}$ is the orbit of a fixed point, then $\mu(\mathcal{O}) = 0$ when $|A \cap [m]|$ is odd and otherwise $\mu(\mathcal{O}) = 1$.
    \label{lem:muFixedPt}
\end{lemma}
\begin{proof}
    Take $\mathcal{O} \in P_{2m}$ so that $\mathcal{O} = \{A\}$ is the orbit of a fixed point.
    By Lemma~\ref{lem:ee} and Lemma~\ref{lem:eo} we have that $A = A' \uplus A''$ with $A' \subseteq [m]$ and $A'' = w_0(A')$.
    Assume that $|A'| = k$.
    By Lemma~\ref{lem:notfixedpt}, we know M\"{o}bius values when we do not have a fixed point, and we assume to know M\"{o}bius values for the case of fixed points of smaller rank.
    Lemma~\ref{lem:FixedPtInterval} tells us the closed interval $[\{\emptyset\}, \mathcal{O}]$ is isomorphic to $P_{\rk \mathcal{O}}$, and thus from Section~\ref{sec:Whitney2} we understand well the elements of this closed interval by rank.
    We compute 
    \begin{align*}
        \mu(\mathcal{O}) &= - \sum_{\mathcal{T} < \mathcal{O}} \mu(\mathcal{T})\\
        &= -  \frac{1}{2} \sum_{\substack{B \subsetneq A\\ w_0(B) \neq B}} \mu(\{B, w_0(B)\}) - \sum_{\substack{B \subsetneq A\\ w_0(B) = B}} \mu(\{B\})\\
        &= -\frac{1}{2} \left(  \sum_{j = 0}^{k-1} \left(\binom{2k}{2j} - \binom{k}{j}\right) -  \sum_{j = 0}^{k-1} \binom{2k}{2j+1} \right) - \sum_{j = 0}^{\lceil \frac{k}{2} \rceil - 1} \binom{k}{2j} \\
        &= - \frac{1}{2} \sum_{j = 0}^{2k-1} (-1)^j \binom{2k}{j} + \frac{1}{2} \sum_{j = 0}^{k-1}  \binom{k}{j} - \sum_{j = 0}^{\lceil \frac{k}{2} \rceil - 1} \binom{k}{2j}\\
        &= \frac{1}{2} + \frac{1}{2} \sum_{j = 0}^{k-1}  \binom{k}{j} - \sum_{j = 0}^{\lceil \frac{k}{2} \rceil - 1} \binom{k}{2j}\\
        &= \frac{1}{2} - \frac{1}{2} \sum_{j = 0}^{k-1} (-1)^j  \binom{k}{j} \\
        &= \frac{1}{2} + \frac{(-1)^k}{2} 
    \end{align*}
    and find the result holds by induction because $k = |A \cap [m]|$.
\end{proof}

For $n = 2k-1$ we see that $w_0 = (1, 2k-1)(2,2k-2) \cdots (k-1,k+1)$ and hence $k$ is fixed.
It follows that $P_{2k-1} \cong P_{2k-2} \times B_1$ where $B_1$ is thought of as the Boolean lattice consisting of all subsets of $\{k\}$.
This is observed in more generality in~\cite[Section 4]{duffus2012}.
This product decomposition of $P_n$ for odd $n$ can be useful to us in calculating M\"{o}bius values and characteristic polynomials.
For any two posets $P$ and $Q$ one has that $\mu_{P\times Q}((x,y)) = \mu_P(x) \mu_Q(y)$ and $\chi(P \times Q,t) = \chi(P,t) \chi(Q,t)$.

\begin{theorem}
If $\mathcal{O} \in P_n$, then
\[\mu(\mathcal{O}) =  \begin{cases}0 & \mathcal{O} = \{A\} \text{ and } \big|A \cap \big[ \lfloor \frac{n}{2} \rfloor \big] \big| \text{ is odd,} \\ (-1)^{\rk \mathcal{O}} & \text{otherwise.}  \end{cases}\]
\label{thm:mobius}
\end{theorem}
\begin{proof}
    All the cases where $\mathcal{O}$ is not the orbit of a fixed point are handled by Lemma~\ref{lem:notfixedpt}.
    The cases where $\mathcal{O}$ is the orbit of the fixed point are handled by Lemma~\ref{lem:muFixedPt} and the earlier made observation that $P_{2m+1} = P_{2m} \times B_1$.
\end{proof}

\begin{figure}
\centering
\begin{tikzpicture}
\node (t) at (0,4) {$\{1,2,4\} \sim \{1,3,4\}$};
\node (z) at (0,2) {$\{1,4\}$};
\node (y) at (-3,2) {$\{1,2\} \sim \{3,4\}$};
\node (x) at (3,2) {$\{1,3\} \sim \{2,4\}$};
\node (b) at (0,0) {$\{1\} \sim \{4\}$};

\draw (b) -- (x);
\draw (b) -- (y);
\draw (b) -- (z);
\draw (x) -- (t);
\draw (y) -- (t);
\draw (z) -- (t);
\end{tikzpicture}
\caption{A closed interval of rank $2$ in $P_4$.}
\label{fig:P4}
\end{figure}
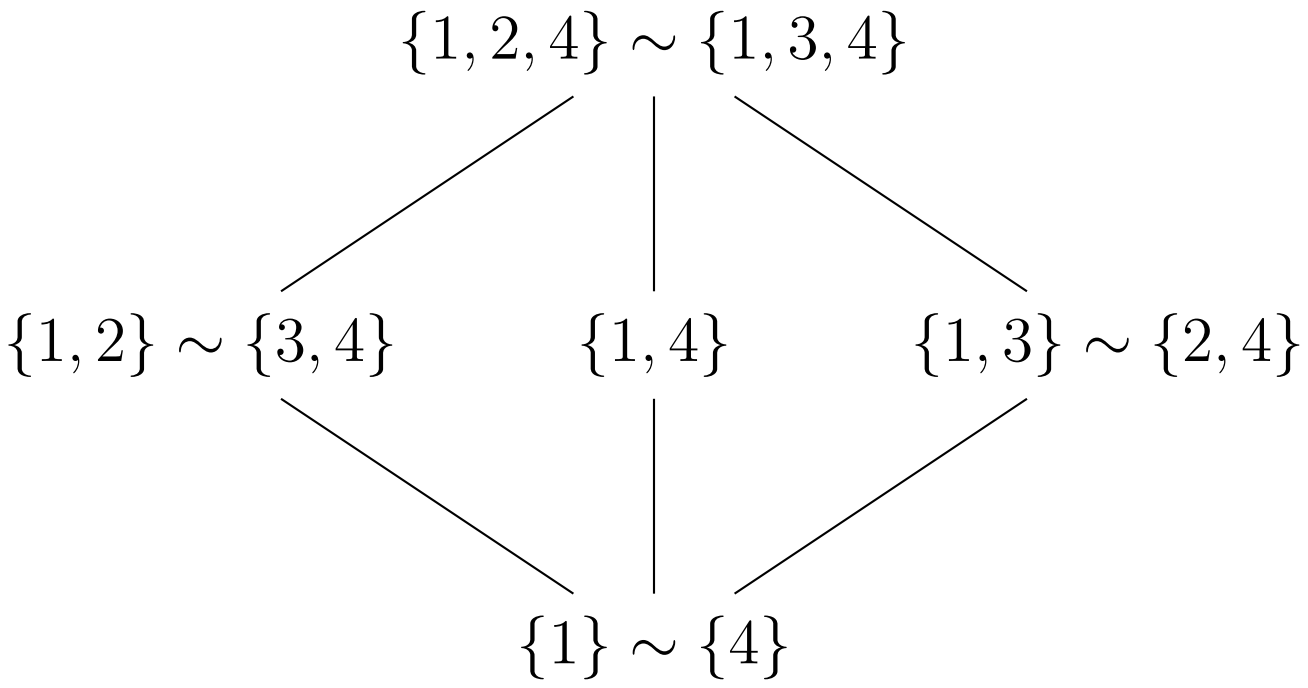

\begin{remark}
    Theorem~\ref{thm:mobius} shows that $\mu(x) \in \{-1, 0, 1\}$ for all $x \in P_n$.
    This is not true for the two-variable M\"obius function.
    For example, in $P_4$ one has $\mu(\{\{1\}, \{4\}\}, \{\{1,2,4\}, \{1,3,4\}\}) = 2$ (see Figure~\ref{fig:P4}).
    This example gives a closed rank $2$ interval with $5$ elements, which also demonstrates that the poset is not \emph{thin}.
    \label{rem:thin}
\end{remark}


\begin{theorem}
For any $0 \leq k \leq n$
\[w_k(P_n) = 
    \begin{cases}
        \frac{1}{2}\left(\binom{n}{k} + (-1)^{k/2}\binom{n/2}{k/2}\right) & \text{if } n \text{ is even and } k \text{ is even;}\\
        -\frac{1}{2}\binom{n}{k} & \text{if } n \text{ is even and } k \text{ is odd;}\\
        \frac{1}{2}\left(\binom{n}{k} + (-1)^{k/2}\binom{(n-1)/2}{k/2}\right)  & \text{if } n \text{ is odd and } k \text{ is even;}\\
        -\frac{1}{2}\left(\binom{n}{k} + (-1)^{(k-1)/2}\binom{(n-1)/2}{(k-1)/2}\right) & \text{if } n \text{ is odd and } k \text{ is odd.}\\
    \end{cases}
\]
give the Whitney numbers of the first kind for $P_n$.
\label{thm:Whitney1}
\end{theorem}
\begin{proof}
By Theorem~\ref{thm:mobius}
\[w_k(P_n) = (-1)^k \left(W_k(P_n) - \Bigg| \left\{\mathcal{O} : \rk \mathcal{O} = k, \mathcal{O} = \{A\}, \text{and } \big|A \cap \left[ \left\lfloor \frac{n}{2} \right\rfloor \right] \Big| \text{ is odd} \right\} \Bigg|\right) \]
for any $0 \leq k \leq  n$.
We know the values of $W_k(P_n)$ in all cases from Theorem~\ref{thm:Whitney2}.
Recall that the orbits of fixed points are described in Lemma~\ref{lem:ee}~-~Lemma~\ref{lem:oo}.
The formulas for $w_k(P_n)$ then follow. 
\end{proof}

\begin{corollary}
For any $n \geq 1$,
    \[\sum_{k=0}^n|w_k(P_n)| = 2^{n-1}\]
\end{corollary}
\begin{proof}
    We use Theorem~\ref{thm:Whitney1} and consider the case where $n$ is even.
    Then we have
    \[\sum_{k=0}^n |w_k(P_n)| = \frac{1}{2} \sum_{k=0}^n \binom{n}{k} + \frac{1}{2} \sum_{j=0}^{n/2} (-1)^j \binom{n/2}{j} = 2^{n-1}\]
    and the corollary is proven for even $n$.
    The case when $n$ is odd is analogous, except we have two alternating sums of binomial coefficients that sum to zero.
\end{proof}

\begin{lemma}
        If $n$ is odd, then $\chi(P_n,t) = (t-1)\chi(P_{n-1},t)$.
    \label{lem:times(t-1)}
\end{lemma}
\begin{proof}
The lemma follows because $\chi(B_m, t) = (t-1)^m$ for any $m$, and so $\chi(B_1, t) = t-1$ because $P_n = P_{n-1} \times B_1$ when $n$ is odd.
\end{proof}

\begin{corollary}
For any $n$,
\[\chi(P_n,t) = (t-1)^{\lceil \frac{n}{2} \rceil} f_{\lfloor \frac{n}{2} \rfloor}(t)\]
where
\[f_m = \frac{1}{2} \left((t-1)^m + (t+1)^m\right) = \sum_{j=0}^{\lfloor \frac{m}{2} \rfloor} \binom{m}{2j} t^{m-2j}.\]
\label{cor:char}
\end{corollary}
\begin{proof}
By Lemma~\ref{lem:times(t-1)}, it suffices to prove the corollary for $n$ even.
So, we assume $n=2m$ is even and use Theorem~\ref{thm:Whitney1}.
\begin{align*}
    \chi(P_{2m},t) &= \sum_{k=0}^{2m} w_k(P_{2m}) t^{2m-k}\\
    &= \frac{1}{2}\sum_{k=0}^{2m} \binom{2m}{k}(-1)^k t^{2m-k} + \frac{1}{2}\sum_{j=0}^{m} \binom{m}{j} (-1)^j t^{2m-2j}\\
    &= \frac{1}{2} (t-1)^{2m} + \frac{1}{2}(t^2-1)^m\\
    &= \frac{1}{2}(t-1)^{2m} + \frac{1}{2}(t-1)^m(t+1)^m\\
    &= (t-1)^m \left(\frac{1}{2} (t-1)^m + \frac{1}{2} (t+1)^m\right)\\
    &= (t-1)^m \sum_{j=0}^{\lfloor \frac{m}{2} \rfloor}\binom{m}{2j} t^{m-2j}
\end{align*}
and the corollary is proven.
\end{proof}

\section{Topology}

\subsection{Some topological results}
We now turn our attention to some topological aspects of $\Delta(\overline{P}_n)$.
We start by reviewing some customary terminology and recommend~\cite{Wachs} for a more thorough overview of poset topology.
Let $\Delta$ be an (abstract) simplicial complex, that is, $\Delta$ is a collection of sets closed under inclusion.
Any element $\sigma \in \Delta$ is called a \emph{face} and its dimension is said to be $\dim \sigma = |\sigma| - 1$.
Any face is itself a simplicial complex.
The dimension $\dim \Delta$ is declared to be the maximum of the dimensions of its faces.
A maximal face is called a \emph{facet}, and an abstract simplicial complex is called \emph{pure} if all facets have the same dimension.
A facet of a facet is called a \emph{ridge}.
A pure simplicial complex is a \emph{pseudomanifold with boundary}\footnote{Our definition of pseudomanifold with boundary allows for the boundary to be empty or nonempty. It also does not assume the simplicial complex is strongly connected.} if every ridge is contained in at most two facets.

Since we have removed the top and bottom elements of our poset, we find that $\Delta(\overline{P}_n)$ is a pure simplicial complex with $\dim \Delta(\overline{P}_n) = n-2$.
Let us now observe that, unless $n < 4$, our simplicial complex $\Delta(\overline{P}_n)$ is not a pseudomanifold with boundary.

\begin{proposition}
    For any $n \geq 4$, the order complex $\Delta(\overline{P}_n)$ is not a pseudomanifold with boundary.
    \label{prop:pseudo}
\end{proposition}
\begin{proof}
Facets of an order complex are maximal chains.
So, ridges and the facets they are contained in can be analyzed by looking at a rank $2$ interval.
The interval in Figure~\ref{fig:P4}, which is discussed in Remark~\ref{rem:thin}, will be contained in $\overline{P}_n$ for any $n \geq 4$ implying that $\Delta(\overline{P}_n)$ cannot be a pseudomanifold with boundary.
\end{proof}

\begin{remark}
    Proposition~\ref{prop:pseudo} shows a contrast with Reiner's quotients of Coxeter complexes, which are always pseudomanifolds with boundary~\cite[Proposition 2.4.2]{Reiner}. In Section~\ref{sec:geoquotient} we will look more closely at the specific case of $\Delta(\overline{B}_n)/w_0$.
\end{remark}

A simplicial complex is \emph{shellable} if its facets can be ordered in a particularly nice way.
We omit the technical definition (see~\cite[Section 3.1]{Wachs}) because, as we will see, our order complex is generally not shellable.
A key fact is that a shelling implies the simplicial complex is homotopy equivalent to a wedge of spheres.
For $2 \leq n \leq 5$, we have a shelling order and can understand $\Delta(\overline{P}_n)$ by direct computation.
We summarize these cases in the following proposition.

\begin{proposition}
    For $2 \leq n \leq 5$ the order complex $\Delta(\overline{P}_n)$ is shellable. If $n=2$ or $n=3$, then $\Delta(\overline{P}_n)$ is homeomorphic to a $(n-2)$-dimensional ball. If $n=4$ or $n=5$, then $\Delta(\overline{P}_n)$ is homotopy equivalent to a $(n-2)$-dimensional sphere.
    \label{prop:2345}
\end{proposition}

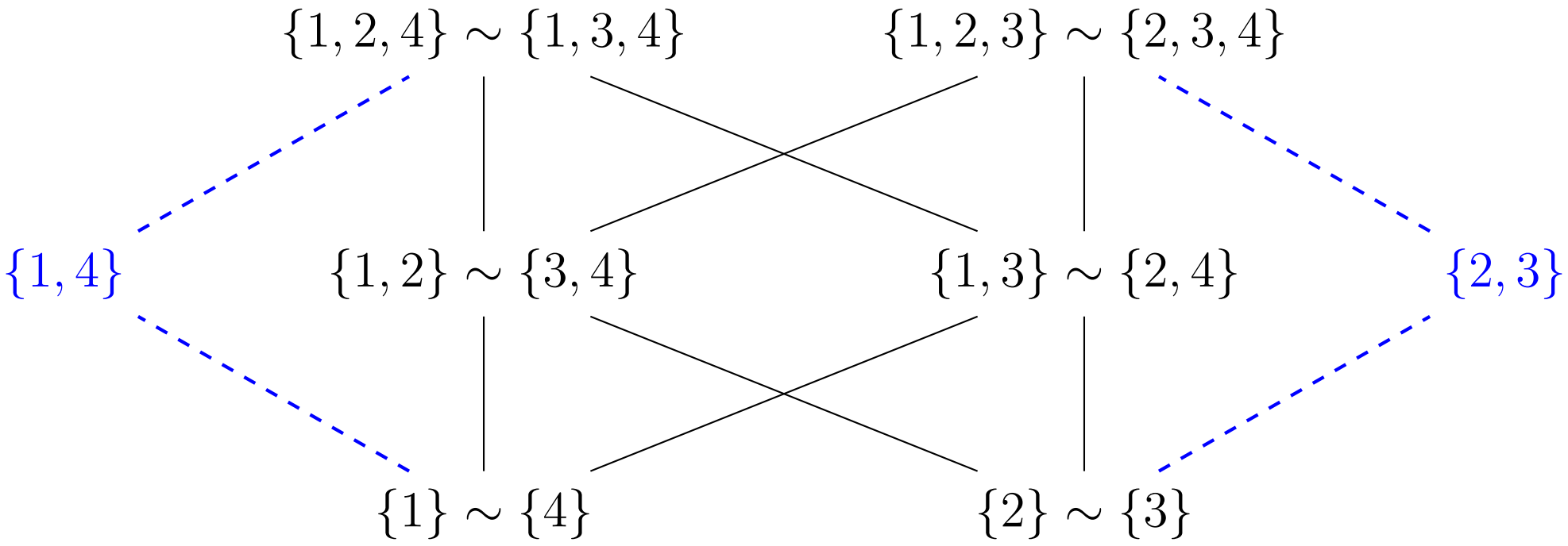
\begin{figure}
\begin{tikzpicture}
\node (t1) at (-0.5,4) {$\{1,2,4\} \sim \{1,3,4\}$};
\node (t2) at (4.5,4) {$\{1,2,3\} \sim \{2,3,4\}$};\
\node (z) at (-0.5,2) {$\{1,2\} \sim \{3,4\}$};
\node (y) at (-4,2) {\color{blue}$\{1,4\}$};
\node (x) at (4.5,2) {$\{1,3\} \sim \{2,4\}$};
\node (w) at (8,2) {\color{blue}$\{2,3\}$};
\node (b1) at (-0.5,0) {$\{1\} \sim \{4\}$};
\node (b2) at (4.5,0) {$\{2\} \sim \{3\}$};

\draw (b1) -- (x);
\draw[blue, dashed, thick] (b1) -- (y);
\draw (b1) -- (z);
\draw (b2) -- (x);
\draw[blue, dashed, thick] (b2) -- (w);
\draw (b2) -- (z);
\draw (x) -- (t1);
\draw[blue, dashed, thick] (y) -- (t1);
\draw (z) -- (t1);
\draw (x) -- (t2);
\draw[blue, dashed, thick] (w) -- (t2);
\draw (z) -- (t2);
\end{tikzpicture}
\caption{The poset $\overline{P}_4$.}
\label{fig:P4bar}
\end{figure}

\begin{example}
To see the $n=4$ case of Proposition~\ref{prop:2345}, we find $\overline{P}_4$ depicted in Figure~\ref{fig:P4bar}, where the portion shown in solid black has an order complex that is the boundary of an octahedron.
The portion shown in dashed blue corresponds to two additional facets attached.
These additional facets can be contracted, illustrating that $\Delta(\overline{P}_4)$ is homotopy equivalent to a $2$-sphere.
\label{ex:P4}
\end{example}

\subsection{Some topological conjectures}
\label{sec:conj}

It now only remains to understand the order complex for $n\geq 6$.
We offer the following conjecture on the \emph{reduced homology groups} (see e.g.,~\cite[Section 1.5]{Wachs}) of $\Delta(\overline{P}_n)$, which we have verified for $6 \leq n \leq 8$ in SageMath~\cite{sagemath}.
The truth of this conjecture implies that $\Delta(\overline{P}_n)$ must lack certain nice properties like being shellable.
Here, for $n\geq 6$, we conjecture the appearance of a non-zero homology group (with torsion) that is not in the top dimension.

\begin{conjecture}
If $n\geq 6$, then
\[\tilde{H}_i( \Delta(\overline{P}_n), \ZZ) = 
\begin{cases}
\ZZ & \text{if } i=n-2 \text{ and } n \pmod 4 \in \{0,1\} \\
\ZZ / 2\ZZ & \text{if } \lceil \frac{n}{2} \rceil \leq i < n-2 \text{ and } i \equiv \lceil \frac{n}{2} \rceil \pmod{2}  \\
0 & \text{otherwise}
\end{cases}\]
\label{conj:homology}
\end{conjecture}

The \emph{reduced Euler characteristic} of a simplicial complex $\Delta$, denoted $\tilde{\chi}(\Delta)$, is the alternating sum of the ranks of the reduced homology groups $\tilde{H}_i(\Delta, \ZZ)$.
From our computation of the M\"obius function, we can confirm that the reduced Euler characteristic $\tilde{\chi}(\Delta(\overline{P}_n))$ is consistent with Conjecture~\ref{conj:homology}.
\begin{corollary}
    For any $n > 0$, 
    \[\tilde{\chi}(\Delta(\overline{P}_n)) = \begin{cases} (-1)^n & n \pmod{4} \in \{0,1\}\\ 0 & \text{otherwise} \end{cases}\]
\end{corollary}
\begin{proof}
``Philip Hall's Theorem'' (see e.g.,~\cite[Proposition 6]{Rota}) tells us that $\tilde{\chi}(\Delta(\overline{P}_n)) = \mu(P_n)$ where $\mu(P_n)$ denotes the M\"obius function of the top element of $P_n$.
The corollary then follows from Theorem~\ref{thm:mobius}.
\end{proof}

Let $\kk$ be a commutative ring.
A simplicial complex $\Delta$ is \emph{Cohen-Macaulay} over $\kk$ if for every \emph{link} of $\Delta$ we have that $\tilde{H}_i$, with coefficients in $\kk$, vanishes for each $i$ strictly less than the dimension of the link.
We refer the reader to~\cite[Section 4.1]{Wachs} for more details.
We note the complex $\Delta$ is considered a link of itself; so, $\tilde{H}_i(\Delta, \kk) = 0$ for all $0 \leq i < \dim \Delta$ whenever $\Delta$ is Cohen-Macaulay over $\kk$.
Conjecture~\ref{conj:homology} prohibits our complex from being Cohen-Macaulay over $\ZZ$ when $n \geq 6$, we do find computational evidence that it is Cohen-Macaulay over $\kk$ where $\kk$ is any field not of characteristic $2$.
The conjecture below has been verified for $2\leq n \leq 8$ with the field $\kk = \QQ$.
We will use $\kk$-CM as a shorthand for Cohen-Macaulay over $\kk$.

\begin{conjecture}
If $n > 0$, then $\Delta(\overline{P}_n)$ is $\kk$-CM whenever $\kk$ is not of characteristic $2$ and thus has a nonnegative $h$-vector.
\label{conj:CM}
\end{conjecture}

The \emph{$f$-vector} of a $(d-1)$-dimensional simplicial complex is the vector $(f_{-1}, f_0, f_1, \dots, f_{d-1})$ where $f_i$ is the number of faces of dimension $i \geq 0$ and $f_{-1} = 1$.
One obtains the \emph{$h$-vector}, written $(h_0, h_1, \dots, h_d)$, by
\[h_k = \sum_{i=0}^k (-1)^{k-i}\binom{d-i}{k-i}f_{i-1}\]
and entries of the $h$-vector can be negative.
However, if a simplicial complex is $\kk$-CM for some $\kk$, then the entries of its $h$-vector are nonnegative.
The $h$-vectors for $\Delta(\overline{P}_n)$ with $2 \leq n \leq 8$ are
\begin{align*}
&(1, 0)\\
&(1, 2, 0)\\
&(1, 5, 3, 1)\\
&(1, 14, 24, 10, 1)\\
&(1, 29, 117, 119, 28, 0)\\
&(1, 64, 496, 944, 497, 56, 0)\\
&(1, 127, 1825, 6351, 6487, 1913, 119, 1)
\end{align*}
and all entries are nonnegative as would be expected from Conjecture~\ref{conj:CM}.

\subsection{Understanding the geometric quotient $\Delta(\overline{B_n})/w_0$}
\label{sec:geoquotient}
When working with $\Delta(\overline{B_n})/w_0$, instead of $\Delta(\overline{P}_n)$, we are able to apply various geometric and topological techniques.
We analyze this geometric quotient now to give further motivation for the conjectures in Section~\ref{sec:conj} and suggest a possible path to proving them with homotopy equivalence.
Since our focus is primarily on combinatorial aspects, we present our arguments briefly and provide references to standard techniques from algebraic topology and type $A_{n-1}$ Lie theory.

The order complex $\Delta(\overline{B}_n)$ can be thought of as the Coxeter complex of type $A_{n-1}$.
The face poset of the boundary of an $(n-1)$-dimensional simplex is $\overline{B}_n$, and $\Delta(\overline{B}_n)$ is homeomorphic to its barycentric subdivision (see, e.g.,~\cite[Example 1.1]{Wachs}).
We can take the standard simplex
\[ \{(x_1,x_2, \dots, x_n) : x_i \geq 0, \sum_{i=1}^nx_i = 1\} \subseteq \RR^n\]
in $\RR^n$
and let $c=(\frac{1}{n}, \frac{1}{n}, \dots, \frac{1}{n})$ be its barycenter.
Also, let $\lVert \cdot \rVert$ denote the Euclidean norm on $\RR^n$, then mapping the boundary of the simplex by
\[x \mapsto \frac{x-c}{\lVert x-c \rVert}\]
brings us into the $(n-1)$-dimensional subspace
\[V = \{(x_1, x_2, \dots, x_n): \sum_{i=1}^n x_i = 0\} \leq \RR^n\]
as is usual for type $A_{n-1}$.
We can then think of the type $A_{n-1}$ Coxeter complex as 
\[S(V) = \{v \in V : \lVert v \rVert = 1\} \cong S^{n-2}\]
which is an $(n-2)$-dimensional sphere in $V$.
With $S(V)$ we have the usual reflection representation, and our action can be computed by permuting coordinates (see, e.g.,~\cite[Sections 1.1 and 1.15]{Humphreys}.
Thus, $S(V)$ is $S_n$-equivariantly homeomorphic to the order complex $\Delta(\overline{B}_n)$.  

There is an orthogonal decomposition $V = V^{+} \oplus V^{-}$ into eigenspaces $V^+ = \{x \in V : w_0x = x\}$ and $V^- = \{x \in V : w_0 x = -x\}$.
We let $e_i$ denote the $i$th standard basis vector of $\RR^n$.
In $\RR^n$ the dimension of the eigenspace with eigenvalue $+1$ is $\lceil \frac{n}{2} \rceil$ since the $e_i + e_{n-i+1}$ for $1 \leq i \leq \lfloor \frac{n}{2} \rfloor$, along with $e_{\lceil \frac{n}{2} \rceil}$ when $n$ is odd, form an eigenbasis.
Thus, $\dim V^{+} = \lceil \frac{n}{2} \rceil-1$ since we lose a dimension in $V$.
Also, $\dim V^{-} = \lfloor \frac{n}{2} \rfloor$ as $e_i - e_{n-i+1}$ for $1 \leq i \leq \lfloor \frac{n}{2} \rfloor$ give an eigenbasis.
So,
\[S(V) = S(V^+ \oplus V^-) \cong S(V^+) * S(V^-) \cong S^{\lceil \frac{n}{2} \rceil-2} * S^{\lfloor \frac{n}{2} \rfloor-1}\]
where we have used $*$ for the topological join operation (see, e.g., \cite[Exercise 0.18]{Hatcher}).
Quotienting by the action of $w_0$, we have
\[S(V)/w_0 = S(V^+) * S(V^-)/\{\pm 1\} =S^{\lceil \frac{n}{2} \rceil-2} * \RR\PP^{\lfloor \frac{n}{2} \rfloor-1} \]
since $w_0$ fixes $S(V^+)$ and acts as the scalar $-1$ on $S(V^-)$.
In all, we find that
\[\Delta(\overline{B}_n)/w_0 \cong S^{\lceil \frac{n}{2} \rceil-2} * \RR\PP^{\lfloor \frac{n}{2} \rfloor-1}\]
is a join of a sphere and a real projective space.
It follows that
\[\tilde{H}_i( \Delta(\overline{B}_n)/w_0, \ZZ) = 
\begin{cases}
\ZZ & \text{if } i=n-2 \text{ and } n \pmod 4 \in \{0,1\} \\
\ZZ / 2\ZZ & \text{if } \lceil \frac{n}{2} \rceil \leq i < n-2 \text{ and } i \equiv \lceil \frac{n}{2} \rceil \pmod{2}  \\
0 & \text{otherwise}
\end{cases}\]
since joining with the sphere $S^{\lceil \frac{n}{2} \rceil-2}$ shifts (see, e.g.,~\cite[Exercise 2.1.20]{Hatcher} noting that joining with a sphere of higher dimension is iterated suspension)  the known reduced homology of $\RR\PP^{\lfloor \frac{n}{2} \rfloor-1}$~(see, e.g.,~\cite[Example 2.42]{Hatcher}).

Thus, Conjecture~\ref{conj:homology} predicts that the reduced homology of $\Delta(\overline{P}_n)$ matches the reduced homology of $\Delta(\overline{B}_n)/w_0$.
Also, it follows from a more general result of Reiner~\cite[Theorem 2.3.2]{Reiner} that $\Delta(\overline{B}_n)/w_0$ is $\kk$-CM\footnote{Here one has to use a notion of $\kk$-CM not for a simplicial complex but an object known as a simplicial poset.} whenever $\kk$ does not have characteristic $2$, which is exactly the geometric quotient version of Conjecture~\ref{conj:CM}.
This leads us to close with the following question.

\begin{question}
    Are $\Delta(\overline{P}_n)$ and $\Delta(\overline{B}_n)/w_0$ homotopy equivalent?
    \label{q:homotopy}
\end{question}

In Example~\ref{ex:P4} we argued that although $\Delta(\overline{P}_4)$ is not a $2$-sphere, it is homotopy equivalent to one.
We know that $\Delta(\overline{B}_4)/w_0 \cong S^0 * \RR\PP^1 \cong S^2$ , and in the case of $n=4$ this demonstrates Question~\ref{q:homotopy} has an affirmative answer.

\section*{AI Disclosure}
We used the AI model Claude Opus 5.5 to do general proofreading.  Other than this, none of this work was completed using AI. All of the new mathematics presented here is a creation of our own.

\bibliographystyle{alphaurl}
\bibliography{refs}

\end{document}